\documentclass[11pt,a4paper,reqno]{amsart}
\usepackage[T1]{fontenc}
\usepackage{lmodern,microtype}
\usepackage[top=29mm,bottom=29mm,left=32mm,right=32mm]{geometry}
\usepackage{mathtools,amssymb,booktabs,needspace}
\usepackage[unicode,hidelinks,bookmarksnumbered]{hyperref}
\hypersetup{pdftitle={Quantitative Three-Point Oscillations of Kloosterman Sums with Semiprime Moduli},pdfsubject={Analytic number theory}}
\newtheorem{theorem}{Theorem}[section]
\newtheorem{corollary}[theorem]{Corollary}
\newtheorem{lemma}[theorem]{Lemma}
\newtheorem{proposition}[theorem]{Proposition}
\numberwithin{equation}{section}
\newcommand{\F}{\mathbb F}
\newcommand{\e}{\mathrm e}
\title[Three-point oscillations of Kloosterman sums]{Quantitative Three-Point Oscillations of\\ Kloosterman Sums with Semiprime Moduli}
\author[]{Hongze Li and Mingxuan Zhong}
\address{School of Mathematical Sciences, Shanghai Jiao Tong University, 800
Dongchuan Road, Shanghai 200240, China}
\email{lihz@sjtu.edu.cn, zhong2357@sjtu.edu.cn}
\date{}
\begin{document}

\begin{abstract}
Let $K(n)=S(1,1;n)/\sqrt n$ be the normalized Kloosterman sum.
Fix $1/2<\beta<1$ and $\delta,\gamma>0$ with $4\delta<\beta$ and
$\beta+\delta+\gamma<1$. For almost all primes $q\in(Q,2Q]$, there are
$\gg Q^\gamma$ disjoint intervals in $(Q^\beta,2Q^\beta]$, each of length
$O(Q^{\beta-\gamma})$. Each contains primes $p_0<p_1<p_2$ such that
$0<|K(p_iq)|<Q^{-\delta}$ for $i=0,2$ and $|K(p_1q)|>c_\beta$.
Here $c_\beta>0$, and one may take $c_\beta=16/25$ when $\beta>3/4$.
Infinitely many products $n$ of two distinct primes satisfy
$0<|S(1,1;n)|\ll n^{7/18}(\log n)^{1/9}$.
\end{abstract}
\maketitle

\section{Introduction}\label{sec:introduction}

\subsection{Background}
Kloosterman sums first appeared in Poincaré's work on modular functions
\cite{Poincare}. Kloosterman \cite{Kloosterman} used them to count representations
of integers by positive definite quadratic forms in four variables.
For a fixed nonzero integer $a$ and a prime $p\nmid a$, Weil's bound
\cite{Weil} places the real number $S(1,a;p)/\sqrt p$ in $[-2,2]$.
Katz's horizontal Sato--Tate conjecture \cite[Conjecture~1.2.5]{KatzExp}
predicts how often these values fall in a given interval as $p$ varies.
For every fixed interval $I\subseteq[-2,2]$, it asserts that
\[
 \lim_{X\to\infty}\frac{1}{\pi(X)}
 \#\bigl\{p\le X:p\text{ prime},\ p\nmid a,\ S(1,a;p)/\sqrt p\in I\bigr\}
 =\frac{1}{2\pi}\int_I\sqrt{4-t^2}\,dt ,
\]
where $\pi(X)$ counts the primes up to $X$. Katz proved the corresponding
vertical law \cite[Theorem~13.5.3 and Example~13.6]{Katz}. In that setting
$a$ runs through the nonzero residue classes modulo each prime $p$, and the
proportion of values in $I$ tends to the same integral as $p\to\infty$.

The semicircle measure gives mass $1/2$ to each half of $[-2,2]$, so the
horizontal conjecture predicts that each sign has density $1/2$ among the
primes. Even the weaker assertion that $K(p)=S(1,1;p)/\sqrt p$ takes both
signs infinitely often remains open. Fouvry and Michel \cite{FMSigns}
proved that each sign occurs for $\gg X/\log X$ squarefree moduli
$n\in(X,2X]$ with at most $23$ prime factors. Sivak-Fischler \cite{Sivak}
reduced this bound to $18$, Matomäki \cite{Matomaki} to $15$, and Xi
\cite{XiTen,XiSeven} to $10$ and then $7$. Zhang and Zhong \cite{ZhangZhong},
Xiao \cite{Xiao}, and Xiao and Li \cite{XiaoLi} obtained bounds of $6$, $5$,
and $4$, respectively. A preprint of Liu \cite[Theorem~1.1]{LiuThree} reports
the same count for squarefree moduli with at most three prime factors.
For products of two distinct primes, Drappeau and
Maynard \cite[Corollary~1.3]{DrappeauMaynard} obtained sign changes under
an exceptional-zero hypothesis for Dirichlet $L$-functions.

For distinct primes $p,q$, we fix $q$ and study how $|K(pq)|$ varies
with $p$. The Chinese remainder theorem expresses $K(pq)$ as a product of
two normalized sums, one modulo each prime. Both have absolute value at
most $2$. A small value of either factor gives a small product, while a
large product requires both factors to be large at the same $p$.

Michel \cite[Theorem~1]{Michel} showed that, for each fixed $\varepsilon>0$,
the inequalities $|K(pq)|\le\varepsilon$ and $|K(pq)|\ge16/25$ each hold
for a positive proportion of pairs of distinct primes $p,q\le X$.
For almost all primes $q\in(Q,2Q]$, Theorem~\ref{thm:osc} gives many
disjoint short intervals in $(P,2P]$, each containing primes $p_0<p_1<p_2$ with
$0<|K(p_iq)|<\eta$ for $i=0,2$ and $|K(p_1q)|>c$, where $\eta\to0$
and $c>0$ is fixed.

For products $n$ of two distinct primes, Fouvry and Michel
\cite[Corollary~1.1]{FM} proved that $|S(1,1;n)|\le n^{5/12+\varepsilon}$
infinitely often for every $\varepsilon>0$. Corollary~\ref{cor:small}
sharpens this small-value estimate to $0<|S(1,1;n)|\ll n^{7/18}(\log n)^{1/9}$.

\subsection{Notation}
For $a,b\in\mathbb Z$ and an integer $n>1$, write
\[
 S(a,b;n)=\sum_{x\in(\mathbb Z/n\mathbb Z)^\times}
           \e\!\left(\frac{ax+b\bar x}{n}\right),
 \qquad K(n)=\frac{S(1,1;n)}{\sqrt n},
\]
where $\e(t)=\exp(2\pi i t)$ and $\bar x$ is the inverse of $x$ modulo $n$.
For a prime $r$, put $\F_r=\mathbb Z/r\mathbb Z$.
Let $Q\to\infty$, put $L=\log Q$, and write
\[
 \mathcal P=\{p\text{ prime}:P<p\le2P\},\quad
 \mathcal Q=\{q\text{ prime}:Q<q\le2Q\},\quad
 M=\#\mathcal P,\quad N=\#\mathcal Q.
\]
For an interval $I\subseteq(P,2P]$, let $m_I=\#(\mathcal P\cap I)$ and
let $|I|$ denote its length. We give $\mathcal Q$ the uniform probability
measure, so that
\[
 \mathbb E_q f(q)=\frac1N\sum_{q\in\mathcal Q}f(q),\qquad
 \mathbb P_q(E)=\frac{\#\{q\in\mathcal Q:E(q)\}}N.
\]
A statement holds for almost all $q\in\mathcal Q$ if it fails for
$o(N)$ primes as $Q\to\infty$.
We write $\nu$ for the semicircle probability measure on $[-2,2]$
and $U_j$ for the Chebyshev polynomial of the second kind of degree $j$.
All logarithms are natural. Subscripts on $O$, $\ll$ and $\asymp$
indicate dependence on fixed parameters.

\subsection{Main results}
\begin{theorem}[Quantitative three-point oscillations]\label{thm:osc}
Fix $1/2<b_0\le b_1<1$ and let $Q^{b_0}\le P\le Q^{b_1}$.
Let $J=J(Q)$ be a positive integer with $J\to\infty$, and let
$\eta=\eta(Q)>0$ with $\eta\to0$. Suppose that
\begin{equation}\label{eq:scales}
 P^{-1/4}=o(\eta),\qquad \frac{PJ\log Q}{Q}=o(\eta).
\end{equation}
For almost all $q\in\mathcal Q$, there are $\gg J$ pairwise disjoint
closed intervals in $(P,2P]$, each of length at most $4P/J$.
Each interval contains primes $p_0<p_1<p_2$ such that
\begin{equation}\label{eq:pattern}
  0<|K(p_iq)|<\eta\quad(i=0,2),\qquad |K(p_1q)|>c.
\end{equation}
One may take $c=((b_0-1/2)/400)^2$. If $b_0>3/4$, one may take
$c=16/25$. The implied constant in $\gg J$ depends only on $b_0,b_1,c$.

In particular, take $P=Q^\beta$, $\eta=Q^{-\delta}$ and
$J=\lfloor Q^\gamma\rfloor$, where
\begin{equation}\label{eq:powers}
 \tfrac12<\beta<1,\qquad \delta,\gamma>0,\qquad
 4\delta<\beta,\qquad \beta+\delta+\gamma<1.
\end{equation}
For almost all $q\in\mathcal Q$, there are $\gg Q^\gamma$ such disjoint
intervals of length $O(Q^{\beta-\gamma})$, with $b_0=b_1=\beta$ in
the choice of $c$.
\end{theorem}

For each choice of $P,J,\eta$, the exceptional set is a subset of
$\mathcal Q$. The intervals and the primes $p_0,p_1,p_2$ may depend on
$q$. The primes need not be consecutive, and the three sums may have
the same sign.

\begin{corollary}[Small values at semiprime moduli]\label{cor:small}
Infinitely many products $n$ of two distinct primes satisfy
\begin{equation}\label{eq:small-cor}
 0<|S(1,1;n)|\ll n^{7/18}(\log n)^{1/9}.
\end{equation}
Equivalently, $0<|K(n)|\ll n^{-1/9}(\log n)^{1/9}$ for the same $n$.
\end{corollary}

Fouvry and Michel \cite[Corollary~1.1, p.~49]{FM} proved that,
for every $\varepsilon>0$, infinitely many products of two distinct primes
satisfy $|S(1,1;n)|\le n^{5/12+\varepsilon}$. The bound in
\eqref{eq:small-cor} lowers the exponent of $n$ from $5/12$ to $7/18$,
a difference of $1/36$.

\section{Local factors and shrinking intervals}\label{sec:local}

\subsection{Factorization at the two primes}
For a prime $r$ and $u\in\F_r^\times$, put
\[
 F_r(u)=\frac1{\sqrt r}\sum_{y\in\F_r^\times}
           \e\!\left(\frac{\bar u(y+\bar y)}r\right).
\]
For distinct primes $p,q$, the Chinese remainder theorem gives
\begin{equation}\label{eq:crt}
 K(pq)=F_p(q)F_q(p).
\end{equation}
If $\zeta_r=\e(1/r)$, all $r-1$ summands of $\sqrt r\,F_r(u)$ reduce to
$1$ in $\mathbb Z[\zeta_r]/(1-\zeta_r)\simeq\F_r$, so their sum is
$-1$ there and $F_r(u)\ne0$.

\subsection{Complete sums of symmetric powers}
The Chebyshev polynomials satisfy $U_0=1$, $U_1(t)=2t$ and
$U_{j+1}(t)=2tU_j(t)-U_{j-1}(t)$. For $0<\theta<\pi$,
$U_j(\cos\theta)=\sin((j+1)\theta)/\sin\theta$, and
$U_j(\pm1)=(\pm1)^j(j+1)$.
The semicircle measure has density
$d\nu(t)=(2\pi)^{-1}\sqrt{4-t^2}\,dt$ on $[-2,2]$.
Substituting $t=2\cos\theta$ gives, for $j,k\ge0$,
\[
 \int_{-2}^{2}U_j(t/2)U_k(t/2)\,d\nu(t)
 =\frac2\pi\int_0^\pi
   \sin((j+1)\theta)\sin((k+1)\theta)\,d\theta
 =\mathbf1_{j=k}.
\]

\begin{lemma}\label{lem:local-traces}
Let $r$ be an odd prime. Then $|F_r(x)|\le2$ for all $x\in\F_r^\times$.
For each integer $j\ge1$,
\begin{equation}\label{eq:vertical}
 \left|\frac1r\sum_{x\in\F_r^\times}U_j(F_r(x)/2)\right|
 \le\frac{2(j+1)}{\sqrt r}.
\end{equation}
For the same $j$ and every $v\in\F_r$,
\begin{equation}\label{eq:complete}
 \left|\sum_{x\in\F_r^\times}U_j(F_r(x)/2)\e(vx/r)\right|
 \le3(j+1)\sqrt r.
\end{equation}
These trace functions are extended by zero at $x=0$ in complete sums.
\end{lemma}

\begin{proof}
The substitution $z=x^{-1}y$ gives
$F_r(x)=r^{-1/2}S(1,x^{-2};r)$. Let $\mathcal H$ be the pullback of
the normalized rank-two Kloosterman sheaf by $x\mapsto x^{-2}$.
Its trace is $-F_r(x)$, its determinant is one, and its weight is zero,
so $|F_r(x)|\le2$ \cite[Theorem~4.1.1 and \S11.0.2]{Katz}.
For odd $r$, Michel \cite[Proposition~2.6]{Michel} gives geometric
monodromy $\mathrm{SL}_2$, $\operatorname{Swan}_0(\mathcal H)=2$,
and tame ramification at infinity. Thus $\mathcal G=\operatorname{Sym}^j\mathcal H$
is lisse of weight zero on $\mathbb G_m$, with trace $(-1)^j U_j(F_r(x)/2)$.
For $j\ge1$ it is geometrically irreducible of rank $d=j+1$.
It is tame at infinity, and
$\operatorname{Swan}_0(\mathcal G)\le2d$ by \cite[Lemma~2.2]{Michel}.

For a lisse, geometrically irreducible sheaf $\mathcal F$ of weight zero
and rank $>1$ on $\mathbb G_m$, Michel \cite[Lemmas~2.0--2.1]{Michel}
combines the trace formula, the Grothendieck--Ogg--Shafarevich formula
and Deligne's weight bound \cite{Deligne,Trace,GOS} to obtain
\[
 \left|\sum_{x\in\F_r^\times}\operatorname{Tr}(\operatorname{Frob}_x\mid\mathcal F)\right|
 \le \bigl(\operatorname{Swan}_0(\mathcal F)+\operatorname{Swan}_\infty(\mathcal F)\bigr)\sqrt r .
\]
For $\mathcal F=\mathcal G$ this gives $2d\sqrt r$. Dividing by $r$
proves \eqref{eq:vertical}.

For $v\ne0$, twist $\mathcal G$ by the rank-one Artin--Schreier sheaf
with trace $\e(vx/r)$, as in \cite[proof of Proposition~2.8]{Michel}.
The twist remains geometrically irreducible and pure of weight zero.
The rank-one factor is unramified at zero and has slope one at infinity
\cite[Definition~2.2 and Lemma~4.6]{FKMConductor}. The two Swan conductors
of the twist are therefore at most $2d$ and $d$, respectively.
The same estimate gives $(2d+d)\sqrt r$, proving \eqref{eq:complete}.
The case $v=0$ follows from \eqref{eq:vertical}.
\end{proof}

\subsection{Small values in residue classes}
For an odd prime $r$, put
\[
 A_r(f)=\frac1r\sum_{x\in\F_r^\times}f(F_r(x)),\qquad
 \mu_r(h)=A_r(\mathbf1_{(-h,h)}).
\]

\begin{lemma}\label{lem:shrinkingmass}
Suppose $P\to\infty$, $0<h=h(P)<1/4$ and $h^2\sqrt P\to\infty$.
Uniformly for primes $P<r\le2P$,
\begin{equation}\label{eq:window}
 \mu_r(h)\asymp h.
\end{equation}
For every fixed interval $I\subseteq[-2,2]$, open, closed or half-open,
\begin{equation}\label{eq:fixed}
 \frac1r\#\{x\in\F_r^\times:F_r(x)\in I\}=\nu(I)+o(1)
 \qquad(r\to\infty).
\end{equation}
\end{lemma}

\begin{proof}
To prove \eqref{eq:window}, we bound $\mathbf1_{(-h,h)}$ from below and
above by smooth functions and apply $A_r$ to both bounds. Choose a smooth
function $\chi$ on
$\mathbb R$ such that $0\le\chi\le1$, $\chi=1$ on $[-1,1]$, and
$\chi=0$ for $|t|\ge2$. Put $\phi_-(t)=\chi(2t)$ and
$\phi_+(t)=\chi(t)$. Then
\[
 \mathbf1_{[-h/2,h/2]}(t)\le\phi_-(t/h)\le\mathbf1_{(-h,h)}(t)
 \le\phi_+(t/h)\le\mathbf1_{[-2h,2h]}(t).
\]
In particular, $A_r(\phi_-(\cdot/h))\le\mu_r(h)
\le A_r(\phi_+(\cdot/h))$. To apply \eqref{eq:vertical}, we need
the coefficients of $\phi(t/h)$ in the basis $U_j(t/2)$ for each
$\phi\in\{\phi_-,\phi_+\}$.

Put $g_h(\theta)=\phi(2\cos\theta/h)$. Its support in one period
lies where $|\cos\theta|\le h$, in intervals of length $2\arcsin h$
about $\pi/2$ and $3\pi/2$. Their total length is $O(h)$. In each term
of the $s$th derivative, the chain rule gives a bounded derivative of
$\phi$ and at most $s$ derivatives of $2\cos\theta/h$, each $O(h^{-1})$.
Thus $\|g_h^{(s)}\|_\infty\ll_s h^{-s}$ and
$\|g_h^{(s)}\|_1\ll_s h^{1-s}$ on $[0,2\pi]$.

The function $g_h$ is smooth, even and $2\pi$-periodic. Write
$g_h(\theta)=c_0+\sum_{j\ge1}c_j\cos(j\theta)$, where
\[
 c_0=\frac1{2\pi}\int_0^{2\pi}g_h(\theta)\,d\theta,\qquad
 c_j=\frac1\pi\int_0^{2\pi}g_h(\theta)\cos(j\theta)\,d\theta
 \quad(j\ge1).
\]
Thus $|c_j|\ll\|g_h\|_1\ll h$. For $j\ge1$, four integrations by
parts give
\[
 c_j=\frac{1}{\pi j^4}\int_0^{2\pi}
         g_h^{(4)}(\theta)\cos(j\theta)\,d\theta,\qquad
 |c_j|\ll j^{-4}h^{-3}.
\]
All boundary terms cancel by periodicity. The factor $j+1$ in
\eqref{eq:vertical} requires a bound for the following weighted sum
(see also \cite[Example~2.9, p.~69]{FM}). The two bounds for $|c_j|$ meet each other
in order at $j=1/h$. Using $|c_j|\ll h$ below this point and
$|c_j|\ll j^{-4}h^{-3}$ above it gives
\begin{align*}
 \sum_{0\le j\le1/h}(j+1)|c_j|
 &\ll h\sum_{0\le j\le1/h}(j+1)\ll h(1/h)^2=h^{-1},\\
 \sum_{j>1/h}(j+1)|c_j|
 &\ll h^{-3}\sum_{j>1/h}j^{-3}\ll h^{-3}(1/h)^{-2}=h^{-1}.
\end{align*}

For $0<\theta<\pi$ and $j\ge1$, put $t=2\cos\theta$ and $U_{-1}=0$.
Subtracting the sine formulas for $U_j$ and $U_{j-2}$ gives
\[
 U_j(t/2)-U_{j-2}(t/2)
 =\frac{\sin((j+1)\theta)-\sin((j-1)\theta)}{\sin\theta}
 =2\cos(j\theta).
\]
The identity also holds at $\theta=0,\pi$ by continuity. Substitution
in the cosine series gives
\[
 \phi(t/h)=\sum_{j\ge0}d_jU_j(t/2),\qquad
 d_0=c_0-\tfrac12c_2,\qquad d_j=\tfrac12(c_j-c_{j+2})\quad(j\ge1).
\]
Indeed, $U_j$ receives contributions from frequencies $j$ and $j+2$.
Since $j+1\le(j+2)+1$, shifting the second sum by two gives
\[
 \sum_{j\ge0}(j+1)|d_j|
 \ll\sum_{j\ge0}(j+1)|c_j|\ll h^{-1}.
\]
For $0\le\theta\le\pi$ the identity
$U_j(\cos\theta)=\sum_{k=0}^j\exp(i(j-2k)\theta)$ gives
$|U_j(t/2)|\le j+1$ on $[-2,2]$. Thus the series converges absolutely
and uniformly, so we may integrate or average it term by term.

Orthogonality against $U_0=1$ gives $\int U_j(t/2)\,d\nu(t)=0$ for
$j\ge1$. Hence $d_0=\int\phi(t/h)\,d\nu(t)$. In the finite average the
constant term has weight $A_r(1)=(r-1)/r$, so
\begin{align*}
 A_r(\phi(\cdot/h))-(1-1/r)d_0
 &=\sum_{j\ge1}d_j\frac1r\sum_{x\in\F_r^\times}U_j(F_r(x)/2),\\
 \left|A_r(\phi(\cdot/h))-(1-1/r)d_0\right|
 &\le\frac{2}{\sqrt r}\sum_{j\ge1}(j+1)|d_j|
 \ll\frac1{h\sqrt r}
\end{align*}
by \eqref{eq:vertical}. The density of $\nu$ is bounded above and away
from zero on $[-1/2,1/2]$, which contains $[-2h,2h]$. The bounds for
$\phi_-$ and $\phi_+$ imply
\[
 \int\phi_-(t/h)\,d\nu(t)\ge\nu([-h/2,h/2])\gg h,\qquad
 \int\phi_+(t/h)\,d\nu(t)\le\nu([-2h,2h])\ll h.
\]
For the corresponding integral of a smooth function of the trace on $\mathrm{USp}_{2k}$,
see \cite[Lemma~2.5, p.~62]{FM}.
Combining the two finite averages gives absolute constants $c,C,C'>0$
with
\[
 (1-1/r)ch-\frac{C'}{h\sqrt r}\le\mu_r(h)\le
 (1-1/r)Ch+\frac{C'}{h\sqrt r}.
\]
After division by $h$, the error is at most $C'/(h^2\sqrt P)=o(1)$
for every $r>P$. The lower bound is therefore a positive constant
times $h$ for all sufficiently large $P$, proving \eqref{eq:window}.

For the fixed interval in \eqref{eq:fixed}, first take any fixed
polynomial $W=\sum_{j=0}^D w_jU_j(\cdot/2)$. By \eqref{eq:vertical},
\[
 \left|A_r(W)-(1-1/r)w_0\right|
 \le\frac2{\sqrt r}\sum_{j=1}^D(j+1)|w_j|\longrightarrow0,
 \qquad w_0=\int W\,d\nu.
\]
Suppose $I$ is nonempty and write $a=\inf I$, $b=\sup I$. Given
$\varepsilon>0$, choose $\tau>0$ so that the $\tau$-neighborhoods
of $a,b$ have total $\nu$-measure below $\varepsilon$. This is possible
since $\nu$ has no atoms. Choose continuous $g_-,g_+$ on $[-2,2]$ as
follows. Let $g_+$ be one on $[a,b]$ and decrease linearly to zero at
distance $\tau$ from $[a,b]$, remaining zero farther away. On $(a,b)$
put $g_-(t)=\min(1,(t-a)/\tau,(b-t)/\tau)$ and set it to zero elsewhere.
Then $g_-\le\mathbf1_I\le g_+$ whether or not $a,b$ belong to $I$,
and $\int(g_+-g_-)\,d\nu\le\varepsilon$.

By polynomial approximation choose $P_\pm$ with
$\|P_\pm-g_\pm\|_\infty<\varepsilon$. Subtract $\varepsilon$ from $P_-$
and add $\varepsilon$ to $P_+$ to obtain $W_-,W_+$. Then
\[
 W_-\le\mathbf1_I\le W_+,\qquad
 \int(W_+-W_-)\,d\nu
 \le\int(g_+-g_-)\,d\nu+4\varepsilon\le5\varepsilon .
\]
For these fixed polynomials, let $r\to\infty$ in
$A_r(W_-)\le A_r(\mathbf1_I)\le A_r(W_+)$. This gives
\[
 \int W_-\,d\nu\le\liminf_{r\to\infty}A_r(\mathbf1_I)
 \le\limsup_{r\to\infty}A_r(\mathbf1_I)\le\int W_+\,d\nu .
\]
The same two integrals enclose $\nu(I)$. Their difference is at most
$5\varepsilon$ for every $\varepsilon>0$, proving \eqref{eq:fixed}.
\end{proof}

\section{Counting primes with a small local factor}\label{sec:low}
Fix $1/2<b_0\le b_1<1$ and assume
\begin{equation}\label{eq:compact-range}
 Q^{b_0}\le P\le Q^{b_1}.
\end{equation}
For large $Q$, $2P<Q$, so every $q\in\mathcal Q$ is nonzero modulo
each $p\in\mathcal P$. Since $b_0L\le\log P\le b_1L$, the prime number
theorem \cite{Hadamard} gives
\[
 M\sim P/\log P\asymp_{b_0,b_1}P/L,\qquad N\sim Q/L .
\]
For each interval $I\subseteq(P,2P]$, we estimate $\#\{p\in\mathcal P\cap I:|F_p(q)|<h\}$ by comparing it
with $\sum_{p\in\mathcal P\cap I}\mu_p(h)$ and averaging the squared
difference over $q\in\mathcal Q$.

\subsection{A dual large sieve inequality}
Iwaniec's large sieve with prime moduli
\cite[Theorem~2, (1.4)--(1.6), p.~2338]{Iwaniec} gives the following
estimate. Let $U$ be sufficiently large and let $Y,H$ be positive
integers with $Y\le U^2/(\log U)^8$. Put $D=U/\sqrt Y$. For complex
coefficients $a_n$ supported on $1\le n\le Y$ with $(n,H)=1$,
\begin{equation}\label{eq:iwaniec-full}
 \sum_{\substack{\ell\le U\\ \ell\text{ prime}}}\sum_{t=1}^{\ell-1}
 \left|\sum_{n\le Y}a_n\e(tn/\ell)\right|^2
 \ll (1+\Delta)\frac{U^2}{\log D}\sum_{n\le Y}|a_n|^2,
\end{equation}
where the implied constant is absolute and
\[
 \Delta=(\log\log U)^{5/2}
 \prod_{\substack{r\mid H,\ r<D\\r\text{ prime}}}(1-1/r)^{1/2}.
\]
Take
\[
 U=2P,\qquad Y=\lfloor2Q\rfloor,\qquad
 \rho=\tfrac12(b_0-1/2),\qquad
 H=\prod_{\substack{r\le Q^\rho\\r\text{ prime}}}r.
\]
The length condition follows from
$U^2/Y\ge2Q^{2b_0-1}\ge(\log U)^8$ for large $Q$, since
$b_0>1/2$ and $\log U\ll_{b_1}L$. Also
\[
 D\asymp P/\sqrt Q,\qquad
 D\ge\sqrt2\,Q^{b_0-1/2}>Q^\rho,\qquad
 \log D=\log P-\tfrac12 L+O(1)\asymp_{b_0,b_1} L .
\]
Thus every prime divisor of $H$ occurs in the product for $\Delta$.
Expanding the factors $(1-1/r)^{-1}$ as geometric series gives
\[
 \prod_{\substack{r\mid H\\r\ {\rm prime}}}(1-1/r)^{-1}
 =\sum_{\substack{n\ge1\\ r\mid n,\ r\ {\rm prime}\ \Rightarrow\ r\le Q^\rho}}\frac1n
 \ge\sum_{n\le Q^\rho}\frac1n\gg_{b_0} L.
\]
All prime factors of $n\le Q^\rho$ are at most $Q^\rho$, which explains
the inequality. Taking the inverse square root gives
\[
 \Delta\ll_{b_0,b_1}(\log L)^{5/2}L^{-1/2}=o(1),\qquad
 (1+\Delta)\frac{U^2}{\log D}\ll_{b_0,b_1}\frac{P^2}{L}.
\]

Fix a subset $\mathcal S\subseteq\mathcal P$. For an arbitrary complex
vector $(u_q)_{q\in\mathcal Q}$ take $a_q=u_q$ for $q\in\mathcal Q$
and $a_n=0$ elsewhere. Each such $q$ satisfies $q\le Y$ and is
coprime to $H$ since $q>Q>Q^\rho$. Keeping only $\ell=p\in\mathcal S$
in the nonnegative sum \eqref{eq:iwaniec-full} gives
\[
 \sum_{p\in\mathcal S}\sum_{t=1}^{p-1}
 \left|\sum_{q\in\mathcal Q}u_q\e(tq/p)\right|^2
 \le C\frac{P^2}{L}\sum_{q\in\mathcal Q}|u_q|^2,
\]
where $C$ depends only on $b_0,b_1$.

To obtain a squared sum over $q$, we use the large sieve duality
principle \cite[\S2, Lemma~1, p.~122]{MVLarge}. Define the matrix $A$ by
\[
 A_{(p,t),q}=\e(tq/p),\qquad
 (Au)_{p,t}=\sum_{q\in\mathcal Q}u_q\e(tq/p)
 \quad(p\in\mathcal S,\ 1\le t<p).
\]
The previous inequality gives $\|Au\|_2\le (CP^2/L)^{1/2}\|u\|_2$.
For any vector $z$ we have
$\|z\|_2=\sup_{\|u\|_2=1}|\langle u,z\rangle|$ by
Cauchy--Schwarz, with equality for $u=z/\|z\|_2$ when $z\ne0$.
Using this identity for $z=A^*w$ and the defining identity for the adjoint,
\[
 \|A^*w\|_2
 =\sup_{\|u\|_2=1}|\langle u,A^*w\rangle|
 =\sup_{\|u\|_2=1}|\langle Au,w\rangle|
 \le\sup_{\|u\|_2=1}\|Au\|_2\|w\|_2
 \le (CP^2/L)^{1/2}\|w\|_2.
\]
Conjugate transposition gives
$(A^*w)_q=\sum_{p\in\mathcal S}\sum_{t=1}^{p-1}w_{p,t}\e(-tq/p)$.
Thus the square of this inequality reads
\[
 \sum_{q\in\mathcal Q}
 \left|\sum_{p\in\mathcal S}\sum_{t=1}^{p-1}w_{p,t}\e(-tq/p)\right|^2
 \le C\frac{P^2}{L}\sum_{p\in\mathcal S}\sum_{t=1}^{p-1}|w_{p,t}|^2.
\]
For arbitrary $v_{p,t}$ put $w_{p,t}=v_{p,p-t}$. At each fixed $p$,
$s=p-t$ permutes $1,\ldots,p-1$, so $\sum_t|w_{p,t}|^2=\sum_t|v_{p,t}|^2$.
Since $q$ is an integer,
\[
 \sum_{t=1}^{p-1}w_{p,t}\e(-tq/p)
 =\sum_{s=1}^{p-1}v_{p,s}\e(-q+sq/p)
 =\sum_{s=1}^{p-1}v_{p,s}\e(sq/p).
\]
Substituting both identities in the squared estimate gives
\begin{equation}\label{eq:row-dual-sieve}
 \sum_{q\in\mathcal Q}
 \left|\sum_{p\in\mathcal S}\sum_{t=1}^{p-1}v_{p,t}\e(tq/p)\right|^2
 \ll_{b_0,b_1}\frac{P^2}{L}
       \sum_{p\in\mathcal S}\sum_{t=1}^{p-1}|v_{p,t}|^2 .
\end{equation}

\subsection{The number of small values in an interval}
For $0<h<1/4$, let $f_{p,h}$ be the indicator of
$\{x\in\F_p^\times:|F_p(x)|<h\}$, with $f_{p,h}(0)=0$. Set
$T_{p,h}=f_{p,h}-\mu_p(h)$. For a function $T$ on $\F_p$, write
$\widehat T(t)=p^{-1}\sum_{x\bmod p}T(x)\e(-tx/p)$.
For $x,y\in\F_p$, the sum $\sum_{t\bmod p}\e(t(y-x)/p)$ is $p$ when
$x=y$ and zero otherwise. Substituting the definition of $\widehat T$
gives the following formulas for inversion and Parseval's formula.
\begin{align*}
 \sum_{t\bmod p}\widehat T(t)\e(ty/p)
 &=\frac1p\sum_{x\bmod p}T(x)\sum_{t\bmod p}\e(t(y-x)/p)=T(y),\\
 \sum_{t\bmod p}|\widehat T(t)|^2
 &=\frac1{p^2}\sum_{x,y\bmod p}T(x)\overline{T(y)}
        \sum_{t\bmod p}\e(t(y-x)/p)=\frac1p\sum_{x\bmod p}|T(x)|^2.
\end{align*}
Write $\mu=\mu_p(h)=p^{-1}\sum_{x\bmod p}f_{p,h}(x)$. Since the
average is taken over all $p$ residues, $\widehat T_{p,h}(0)=\mu-\mu=0$.
The function $T_{p,h}$ equals $1-\mu$ on a proportion $\mu$ of the
residues and $-\mu$ on the remaining proportion $1-\mu$. Hence
\begin{equation}\label{eq:boolean-variance}
 \sum_{t=1}^{p-1}|\widehat T_{p,h}(t)|^2
 =\frac1p\sum_{x\bmod p}|T_{p,h}(x)|^2
 =\mu(1-\mu)^2+(1-\mu)\mu^2=\mu(1-\mu).
\end{equation}

Assume $h^2\sqrt P\to\infty$. By \eqref{eq:window}, there are absolute
constants $c_1,c_2>0$ such that $c_1h\le\mu_p(h)\le c_2h$ for every
$p\in\mathcal P$ once $Q$ is large. Fix an interval $I\subseteq(P,2P]$
with $m_I\ge1$, and apply \eqref{eq:row-dual-sieve} with
$\mathcal S=\mathcal P\cap I$ and $v_{p,t}=\widehat T_{p,h}(t)$.
Since the omitted coefficient $t=0$ vanishes, inversion gives
\begin{align*}
 \sum_{q\in\mathcal Q}\left|\sum_{p\in\mathcal S}T_{p,h}(q)\right|^2
 &=\sum_{q\in\mathcal Q}\left|\sum_{p\in\mathcal S}\sum_{t=1}^{p-1}
          \widehat T_{p,h}(t)\e(tq/p)\right|^2\\
 &\ll_{b_0,b_1}\frac{P^2}{L}
       \sum_{p\in\mathcal S}\mu_p(h)(1-\mu_p(h))
 \ll_{b_0,b_1}\frac{P^2m_Ih}{L}.
\end{align*}
The last inequality uses $\mu_p(h)(1-\mu_p(h))\le\mu_p(h)\le c_2h$
at each $p$. Dividing by $Nm_I^2$ gives
\begin{equation}\label{eq:block-variance}
 \mathbb E_q\left|\frac1{m_I}\sum_{p\in\mathcal P\cap I}T_{p,h}(q)\right|^2
 \ll_{b_0,b_1}\frac{P^2h}{LNm_I}.
\end{equation}

\begin{proposition}\label{prop:low}
Assume \eqref{eq:compact-range}. Fix $A\ge1$, let $J\ge1$ be an integer,
and put $B=\lceil AJ\rceil$, $m=M/B$. Partition $(P,2P]$ into
consecutive half-open intervals $I_1,\ldots,I_B$ with
$m_{I_i}\in\{\lfloor m\rfloor,\lceil m\rceil\}$. Suppose $0<h<1/4$ and
\begin{equation}\label{eq:low-regime}
 h^2\sqrt P\longrightarrow\infty,\qquad
 \frac{PJL}{Qh}\longrightarrow0,\qquad hm\longrightarrow\infty.
\end{equation}
There is an absolute constant $c_0>0$ such that for all but $o(N)$
primes $q\in\mathcal Q$,
\[
 \#\{p\in\mathcal P\cap I_i:|F_p(q)|<h\}\ge c_0h m_{I_i}
 \qquad\text{for all but }o(B)\text{ indices }i.
\]
Every $p$ counted here satisfies $0<|K(pq)|<2h$.
\end{proposition}

\begin{proof}
First fix $I\in\{I_1,\ldots,I_B\}$ and count the $q$ for which the
asserted lower bound on this interval fails. Write
\[
 X_I(q)=\sum_{p\in\mathcal P\cap I}f_{p,h}(q),\qquad
 M_I(h)=\sum_{p\in\mathcal P\cap I}\mu_p(h),\qquad
 D_I(q)=\frac{X_I(q)-M_I(h)}{m_I}.
\]
Here $X_I(q)$ counts the primes $p\in I$ with $|F_p(q)|<h$, while
$M_I(h)$ is a sum of averages over residues modulo the individual
primes $p$. Their difference is $m_I D_I(q)=\sum_{p\in\mathcal P\cap I}T_{p,h}(q)$.
Take $c_0=c_1/2$. Since $M_I(h)\ge c_1hm_I$, we have
\[
 X_I(q)<c_0hm_I\quad\Longrightarrow\quad
 D_I(q)<\frac{c_0hm_I-c_1hm_I}{m_I}=-c_0h .
\]
The indicator of this case is at most $|D_I(q)|^2/(c_0h)^2$.
Averaging over $q$ and applying \eqref{eq:block-variance} gives
\[
 \mathbb P_q(X_I(q)<c_0hm_I)
 \le\frac{\mathbb E_q|D_I(q)|^2}{c_0^2h^2}
 \ll_{b_0,b_1}\frac{1}{h^2}\frac{P^2h}{LNm_I}.
\]
Since $hm\to\infty$ and $h<1/4$, we have $m\to\infty$, hence
$m_I=m+O(1)\asymp M/B$. Also $AJ\le B\le(A+1)J$. Using
$m_I\asymp_{b_0,b_1,A}P/(JL)$ and $N\asymp Q/L$ now gives
\[
 \frac{P^2}{LNm_Ih}
 \ll_{b_0,b_1,A}\frac{P^2}{Lh}\cdot\frac LQ\cdot\frac{JL}{P}
 =\frac{PJL}{Qh}=:s.
\]
By \eqref{eq:low-regime}, $s\to0$. This bound holds for each $I$.

Next count the indices $i$ for each fixed $q$. Define
\[
 \mathcal D(q)=\{1\le i\le B:X_{I_i}(q)<c_0hm_{I_i}\},
 \qquad R(q)=\#\mathcal D(q)/B .
\]
Counting the pairs $(q,i)$ with $i\in\mathcal D(q)$ in either order gives
\[
 \mathbb E_q R(q)=\frac1{NB}\sum_{q\in\mathcal Q}\sum_{i=1}^B
 \mathbf1_{\{i\in\mathcal D(q)\}}
 =\frac1B\sum_{i=1}^B\mathbb P_q(X_{I_i}(q)<c_0hm_{I_i})
 \ll_{b_0,b_1,A}s .
\]
Put $\mathcal E_h=\{q\in\mathcal Q:R(q)>\sqrt s\}$. Markov's inequality
gives
\[
 \frac{\#\mathcal E_h}{N}\le\frac{\mathbb E_qR(q)}{\sqrt s}
 \ll_{b_0,b_1,A}\sqrt s=o(1),\qquad
 \#\mathcal D(q)\le B\sqrt s=o(B)\quad(q\notin\mathcal E_h).
\]
Thus $\mathcal D(q)$ may depend on $q$, but $B\sqrt s$ bounds its size
for every remaining $q$. For $i\notin\mathcal D(q)$ at least
$c_0hm_{I_i}$ primes $p\in\mathcal P\cap I_i$ satisfy $|F_p(q)|<h$.
For each such $p$, the two factors in \eqref{eq:crt} are nonzero and
$|F_q(p)|\le2$, so $0<|K(pq)|=|F_p(q)F_q(p)|<2h$.
\end{proof}

\begin{lemma}\label{lem:row-fixed}
Assume \eqref{eq:compact-range} and fix $0<a<2$. Uniformly outside a
set of $o(N)$ primes $q\in\mathcal Q$,
\[
 \frac1M\#\{p\in\mathcal P:|F_p(q)|\le a\}=\nu([-a,a])+o(1).
\]
\end{lemma}

\begin{proof}
Set $I_a=[-a,a]$ and let $f_{p,a}^*$ be the indicator on $\F_p$ of
$\{x\in\F_p^\times:F_p(x)\in I_a\}$. Put
$\mu_{p,a}=p^{-1}\sum_{x\bmod p}f_{p,a}^*(x)$ and
$T_{p,a}^*=f_{p,a}^*-\mu_{p,a}$. Write the proportion at $q$ and the
average of the local proportions as
\[
 A(q)=\frac1M\sum_{p\in\mathcal P}f_{p,a}^*(q),\qquad
 \bar\mu_a=\frac1M\sum_{p\in\mathcal P}\mu_{p,a}.
\]
Adding and subtracting $\bar\mu_a$ gives $A(q)-\nu(I_a)=D(q)+B_a(P)$,
where
\[
 D(q)=A(q)-\bar\mu_a=\frac1M\sum_{p\in\mathcal P}T_{p,a}^*(q),
 \qquad B_a(P)=\bar\mu_a-\nu(I_a).
\]
First, $B_a(P)$ is independent of $q$. By \eqref{eq:fixed},
$\mu_{p,a}\to\nu(I_a)$ as $p\to\infty$. Every $p\in\mathcal P$
exceeds $P$, so
\[
 |B_a(P)|\le\frac1M\sum_{p\in\mathcal P}|\mu_{p,a}-\nu(I_a)|
 \le\sup_{p\in\mathcal P}|\mu_{p,a}-\nu(I_a)|=o(1).
\]

Next apply \eqref{eq:row-dual-sieve} with $\mathcal S=\mathcal P$ and
$v_{p,t}=\widehat{T_{p,a}^*}(t)$. The computation in
\eqref{eq:boolean-variance} gives $\widehat{T_{p,a}^*}(0)=0$ and
$\sum_{t=1}^{p-1}|\widehat{T_{p,a}^*}(t)|^2
=\mu_{p,a}(1-\mu_{p,a})\le1$. By inversion and the definition of $D$,
\begin{align*}
 \mathbb E_q|D(q)|^2
 &=\frac1{NM^2}\sum_{q\in\mathcal Q}
    \left|\sum_{p\in\mathcal P}\sum_{t=1}^{p-1}
       \widehat{T_{p,a}^*}(t)\e(tq/p)\right|^2\\
 &\ll_{b_0,b_1}\frac{P^2}{LNM^2}
          \sum_{p\in\mathcal P}\mu_{p,a}(1-\mu_{p,a})
 \ll_{b_0,b_1}\frac{P^2}{LNM}.
\end{align*}
Now $N\asymp Q/L$, $M\asymp P/L$, and
\[
 \frac{P^2}{LNM}\ll_{b_0,b_1}
 \frac{P^2}{L}\cdot\frac LQ\cdot\frac LP
 =\frac{PL}{Q}=:t\le Q^{b_1-1}L\longrightarrow0 .
\]
Define $\mathcal E_a=\{q\in\mathcal Q:|D(q)|>t^{1/4}\}$.
Every $q\in\mathcal E_a$ contributes more than $t^{1/2}$ to the
sum of squares, so
\[
 t^{1/2}\#\mathcal E_a\le\sum_{q\in\mathcal E_a}|D(q)|^2
 \le\sum_{q\in\mathcal Q}|D(q)|^2\ll_{b_0,b_1}Nt.
\]
Thus $\#\mathcal E_a/N\ll_{b_0,b_1}t^{1/2}=o(1)$. For every
$q\in\mathcal Q\setminus\mathcal E_a$, we have $|D(q)|\le t^{1/4}$.
Adding the bound for $B_a(P)$ gives the uniform estimate
\[
 \max_{q\in\mathcal Q\setminus\mathcal E_a}|A(q)-\nu(I_a)|
 \le t^{1/4}+\sup_{p\in\mathcal P}|\mu_{p,a}-\nu(I_a)|=o(1).
\]
\end{proof}

\section{Large values for a fixed prime factor}\label{sec:high}

\begin{proposition}\label{prop:high}
Fix $1/2<b_0\le b_1<1$ and let $Q^{b_0}\le P\le Q^{b_1}$.
Uniformly in $P$, all but $o(N)$ primes $q\in\mathcal Q$ satisfy
\begin{equation}\label{eq:row-high}
 \#\{p\in\mathcal P:|K(pq)|>c\}\ge\theta M.
\end{equation}
One may take $c=((b_0-1/2)/400)^2$ and $\theta=1/2$.
If $b_0>3/4$, one may take $c=16/25$ and an absolute constant $\theta>0$.
\end{proposition}

For fixed $0<a<2$ and $q\in\mathcal Q$, put
\[
 E_1(q)=\{p\in\mathcal P:|F_p(q)|\le a\},\qquad
 E_2(q)=\{p\in\mathcal P:|F_q(p)|\le a\}.
\]
For $p\in\mathcal P\setminus(E_1(q)\cup E_2(q))$, both local factors
have absolute value greater than $a$, so \eqref{eq:crt} gives
\[
 \#\{p\in\mathcal P:|K(pq)|>a^2\}
 \ge M-\#(E_1(q)\cup E_2(q))
 \ge M-\#E_1(q)-\#E_2(q).
\]
Lemma~\ref{lem:row-fixed} estimates $\#E_1(q)/M$ by $\nu([-a,a])+o(1)$
uniformly except a set of $o(N)$ primes $q$. For $E_2(q)$ we must
count prime arguments $p\in(P,2P]$ of the single function $F_q$.
We first bound this count for small fixed $a$ by an upper bound sieve.
When $b_0>3/4$, a prime sum estimate will give its asymptotic value
also at $a=4/5$.

\subsection{An upper bound for the prime count}

Write $\mu$ for the M\"obius function, $\varphi$ for Euler's totient
function, and $[d,e]$ for the least common multiple of $d$ and $e$.
We use coefficients $\lambda_d$ supported on $d\le z<P$ with
$\lambda_1=1$. The weight $(\sum_{d\mid n}\lambda_d)^2$ equals $1$
at each prime in $(P,2P]$ and is nonnegative for every $n$.
Expanding it reduces the upper bound for $\#E_2(q)$ to sums over
multiples of $[d,e]$.
This is Selberg's $\Lambda^2$ upper bound sieve with density $g(d)=1/d$
\cite[\S2, (8)--(10), p.~288]{Selberg}.

\begin{lemma}\label{lem:selberg-high}
Let $z\ge2$, $\mathcal D_z=\{d\le z:\mu(d)^2=1\}$, and
$G=\sum_{u\in\mathcal D_z}1/\varphi(u)$. There are real coefficients
$\lambda_d$ supported on $\mathcal D_z$ such that
\[
 \lambda_1=1,\qquad |\lambda_d|\le1,\qquad
 \sum_{d,e\in\mathcal D_z}\frac{\lambda_d\lambda_e}{[d,e]}=\frac1G,
 \qquad G\ge\log z.
\]
\end{lemma}

\begin{proof}
Write $S$ for the sum over $d,e$ and set
$y_u=\sum_{d\in\mathcal D_z,\,u\mid d}\lambda_d/d$.
Using $1/[d,e]=(d,e)/(de)$ and $(d,e)=\sum_{u\mid(d,e)}\varphi(u)$ gives
\begin{align*}
 S&=\sum_{d,e\in\mathcal D_z}\frac{\lambda_d}{d}\frac{\lambda_e}{e}
               \sum_{u\mid(d,e)}\varphi(u)\\
  &=\sum_{u\in\mathcal D_z}\varphi(u)
       \left(\sum_{\substack{d\in\mathcal D_z\\ u\mid d}}
                    \frac{\lambda_d}{d}\right)^2
    =\sum_{u\in\mathcal D_z}\varphi(u)y_u^2 .
\end{align*}
To express the constraint $\lambda_1=1$ in these variables,
invert the sum defining $y_u$. For each $d\in\mathcal D_z$,
\[
 \sum_{\substack{u\in\mathcal D_z\\d\mid u}}\mu(u/d)y_u
 =\sum_{\substack{v\in\mathcal D_z\\d\mid v}}\frac{\lambda_v}{v}
     \sum_{d\mid u\mid v}\mu(u/d)
 =\frac{\lambda_d}{d}.
\]
Indeed, $\mathcal D_z$ contains all divisors of each $v\in\mathcal D_z$,
and the inner sum is $\sum_{k\mid v/d}\mu(k)=\mathbf1_{v=d}$.
Taking $d=1$ gives $\lambda_1=\sum_u\mu(u)y_u$. Thus
\[
 1=\left(\sum_{u\in\mathcal D_z}
      \frac{\mu(u)}{\sqrt{\varphi(u)}}\sqrt{\varphi(u)}y_u\right)^2
 \le\left(\sum_{u\in\mathcal D_z}\frac{\mu(u)^2}{\varphi(u)}\right)
      \left(\sum_{u\in\mathcal D_z}\varphi(u)y_u^2\right)=GS.
\]
Equality holds for $y_u=C\mu(u)/\varphi(u)$, the equality
condition in Selberg's sieve \cite[Ch.~21, (21.6)--(21.8)]{Koukoulopoulos}. Since $\mu(u)^2=1$
on $\mathcal D_z$, the constraint becomes $1=CG$. Take $C=1/G$ and
use the inverse formula to define $\lambda_d$, setting $\lambda_d=0$
for $d\notin\mathcal D_z$. This gives $\lambda_1=1$ and $S=1/G$.

To estimate $\lambda_d$, write $u=dm$ in the inversion formula. For
squarefree $u$, $(d,m)=1$ and $\mu(m)\mu(dm)=\mu(d)\mu(m)^2$. Hence
\[
 \lambda_d=\frac{\mu(d)d}{G\varphi(d)}
       \sum_{\substack{m\le z/d\\(m,d)=1}}\frac{\mu(m)^2}{\varphi(m)}
 \qquad(d\in\mathcal D_z).
\]
For each squarefree $m$ in this sum and each $t\mid d$, we have
$tm\le dm\le z$ and $(tm,d)=t$. Thus $tm$ is squarefree, and
the product determines $t$ and then $m$. Retaining these terms
in $G$ gives
\[
 G\ge
 \sum_{\substack{m\le z/d\\(m,d)=1}}\frac{\mu(m)^2}{\varphi(m)}
      \sum_{t\mid d}\frac1{\varphi(t)},\qquad
 \sum_{t\mid d}\frac1{\varphi(t)}
 =\prod_{\ell\mid d,\ \ell\ {\rm prime}}\left(1+\frac1{\ell-1}\right)
 =\frac d{\varphi(d)}.
\]
It follows that $|\lambda_d|\le1$.

To bound $G$ from below, we group integers by their prime
divisors as in \cite[\S3.2, (3.18), pp.~84--85]{MVClassical}.
Let $\operatorname{rad}(n)$ denote the product of the distinct
primes dividing $n$, with $\operatorname{rad}(1)=1$. For squarefree $d$,
\[
 \sum_{\operatorname{rad}(n)=d}\frac1n
 =\prod_{\ell\mid d,\ \ell\ {\rm prime}}\ \sum_{k\ge1}\ell^{-k}
 =\prod_{\ell\mid d,\ \ell\ {\rm prime}}\frac1{\ell-1}
 =\frac1{\varphi(d)}.
\]
The empty product for $d=1$ equals one. Every $n\le z$ has $\operatorname{rad}(n)\in\mathcal D_z$, so
summing over $d$ gives
\[
 G\ge\sum_{n\le z}\frac1n
   \ge\int_1^{\lfloor z\rfloor+1}\frac{dt}{t}\ge\log z.
\]
\end{proof}

\subsection{Sums over multiples of a fixed integer}

Fix $0<a<1/4$. To bound $\#E_2(q)$, first choose a polynomial
$W_a\ge\mathbf1_{[-a,a]}$ on $[-2,2]$. Let $\psi_a$ equal $1$ on
$[-a,a]$, vanish for $|t|\ge2a$, and vary linearly for $a\le|t|\le2a$.
Choose a real polynomial $V_a$ with $\|V_a-\psi_a\|_{\infty,[-2,2]}<a/4$.
Then $W_a=V_a+a/4$ satisfies $\psi_a\le W_a\le\psi_a+a/2$.
In the expansion $W_a(t)=\sum_{j=0}^D w_jU_j(t/2)$, orthogonality and
the bound $d\nu/dt\le1/\pi$ give
\[
 w_0=\int W_a\,d\nu\le\nu([-2a,2a])+a/2\le 4a/\pi+a/2<3a.
\]

For $2P<q$ and $1\le\ell<q$, we claim that
\begin{equation}\label{eq:high-ap}
 \sum_{\substack{P<n\le2P\\\ell\mid n}}W_a(F_q(n))
 =\frac{P}{\ell}w_0+O_a(\sqrt q\log(2q)).
\end{equation}
Write $n=\ell v$ and $I_\ell=(P/\ell,2P/\ell]\cap\mathbb Z$. Then
\[
 H:=\#I_\ell=\lfloor2P/\ell\rfloor-\lfloor P/\ell\rfloor
     =P/\ell+O(1).
\]
The term $j=0$ contributes $w_0H$. We estimate each term with $j\ge1$
by completing the sum over $I_\ell$ to sums modulo $q$.
For $j\ge1$ let $G_{j,\ell}(v)=U_j(F_q(\ell v)/2)$ for
$v\in\F_q^\times$, with $G_{j,\ell}(0)=0$. The substitution $x=\ell v$
and \eqref{eq:complete} give, for every $t\bmod q$,
\[
 C_{j,\ell}(t):=\sum_{v\bmod q}G_{j,\ell}(v)\e(tv/q)
 =\sum_{x\in\F_q^\times}U_j(F_q(x)/2)\e(t\bar\ell x/q),
 \qquad |C_{j,\ell}(t)|\le3(j+1)\sqrt q ,
\]
where $\bar\ell$ is the inverse of $\ell$ modulo $q$.

Since $2P<q$, distinct elements of $I_\ell$ give distinct nonzero
residues modulo $q$. For $t\bmod q$, set
$b_\ell(t)=q^{-1}\sum_{u\in I_\ell}\e(-tu/q)$. Additive orthogonality
gives, for each residue $v$,
\[
 \sum_{t\bmod q}b_\ell(t)\e(tv/q)
 =\sum_{u\in I_\ell}\frac1q\sum_{t\bmod q}\e(t(v-u)/q)
 =\sum_{u\in I_\ell}\mathbf1_{v\equiv u\bmod q}
 =\mathbf1_{I_\ell}(v).
\]
Multiplying by $G_{j,\ell}(v)$ and summing over $v\bmod q$ gives
\[
 \sum_{v\in I_\ell}G_{j,\ell}(v)
 =\sum_{t\bmod q}b_\ell(t)C_{j,\ell}(t).
\]
We have $b_\ell(0)=H/q\le1$. Use representatives
$1\le |t|\le(q-1)/2$ for the nonzero residues. Summing the geometric
progression over $H$ consecutive integers and using
$|\sin(\pi t/q)|\ge 2|t|/q$ gives
\[
 |b_\ell(t)|=\frac{|\sin(\pi Ht/q)|}{q|\sin(\pi t/q)|}
 \le\frac1{2|t|},\qquad
 \sum_{t\bmod q}|b_\ell(t)|
 \le 1+2\sum_{t=1}^{(q-1)/2}\frac1{2t}\ll\log(2q).
\]
The bound for $C_{j,\ell}(t)$ holds also at $t=0$. Thus
\[
 \left|\sum_{v\in I_\ell}G_{j,\ell}(v)\right|
 \le\max_{t\bmod q}|C_{j,\ell}(t)|
                \sum_{t\bmod q}|b_\ell(t)|
 \ll(j+1)\sqrt q\log(2q).
\]
Summing these errors over $1\le j\le D$ costs a factor
$\sum_{j=1}^D(j+1)|w_j|$, which depends only on $a$.
Together with $w_0H=w_0P/\ell+O_a(1)$, this proves \eqref{eq:high-ap}.

\begin{proof}[Proof of Proposition~\ref{prop:high} for $b_0>1/2$]
Take
\[
 \xi=\frac{b_0-1/2}{4},\qquad z=Q^\xi,\qquad a=\frac\xi{100}.
\]
For large $Q$ we have $z<P$, $z^2<q$ and $2P<q$. Each prime
$p\in\mathcal P$ has only the divisor $1$ in $\mathcal D_z$, so
$\sum_{d\mid p}\lambda_d=1$. Since $W_a\ge\mathbf1_{[-a,a]}$, we obtain
\begin{align*}
 \#E_2(q)
 &\le \sum_{P<n\le2P}W_a(F_q(n))\left(\sum_{d\mid n}\lambda_d\right)^2\\
 &=\sum_{d,e\in\mathcal D_z}\lambda_d\lambda_e
        \sum_{\substack{P<n\le2P\\{[d,e]}\mid n}}W_a(F_q(n)).
\end{align*}
Here the simultaneous conditions $d\mid n$, $e\mid n$ give $[d,e]\mid n$.
Since $[d,e]\le de\le z^2<q$, apply \eqref{eq:high-ap} with $\ell=[d,e]$.
By Lemma~\ref{lem:selberg-high}, the sum of the main terms is
\[
 w_0P\sum_{d,e\in\mathcal D_z}\frac{\lambda_d\lambda_e}{[d,e]}
 =\frac{w_0P}{G}.
\]
The error in \eqref{eq:high-ap} is uniform in $\ell$. Since
$|\lambda_d|\le1$ and $\#\mathcal D_z\le z$, the total error is
\[
 O_a\!\left(\sqrt q\log(2q)
       \sum_{d,e\in\mathcal D_z}|\lambda_d\lambda_e|\right)
 =O_a(z^2\sqrt Q\log Q).
\]
Using $w_0<3a$ and $G\ge\log z$, we obtain
$\#E_2(q)\le 3aP/\log z+O_a(z^2\sqrt Q\log Q)$.
We compare each term with $M\sim P/\log P$. For the first,
\[
 \frac{3aP}{M\log z}
 =(1+o(1))\frac{3a\log P}{\xi\log Q}
 \le\frac{3ab_1}{\xi}+o(1)=\frac{3b_1}{100}+o(1).
\]
For the second, $P\ge Q^{b_0}$ and $\log P\le b_1\log Q$ give
\[
 \frac{z^2\sqrt Q\log Q}{M}
 \ll Q^{2\xi+1/2-b_0}(\log Q)^2=o(1),
 \qquad 2\xi+\tfrac12-b_0=-\tfrac12(b_0-\tfrac12)<0 .
\]
These bounds hold for every $q\in\mathcal Q$. Outside the exceptional set of
Lemma~\ref{lem:row-fixed}, we also have
$\#E_1(q)/M=\nu([-a,a])+o(1)\le 2a/\pi+o(1)$.
Consequently
\[
 \frac{\#E_1(q)+\#E_2(q)}{M}
 \le \frac{2a}{\pi}+\frac{3b_1}{100}+o(1)<\frac12
\]
for large $Q$, since $a<1/4$ and $b_1<1$. At least $M/2$ primes
$p\in\mathcal P$ then satisfy $|K(pq)|>a^2=((b_0-1/2)/400)^2$.
\end{proof}

\subsection{The threshold \texorpdfstring{$16/25$}{16/25}}

\begin{proof}[Proof of Proposition~\ref{prop:high} for $b_0>3/4$]
Take $a=4/5$.
Michel obtained the threshold $16/25$ for $|K(pq)|$ by
intersecting two sets of prime pairs \cite[Theorem~1 and \S IV]{Michel}.
Fouvry, Kowalski and Michel used the same argument for hyper-Kloosterman
sums \cite[\S5.2, proof of Proposition~5.1]{FKM}. Here we estimate the
two sets of primes $p$ for each $q$ outside a set of size $o(N)$.
To obtain the proportion $\#E_2(q)/M$, we compare
averages of $U_j(F_q(p)/2)$ over $p\in\mathcal P$ with their
semicircle integrals. For $j=0$ both are one. For each fixed $j\ge1$
the integral is zero, so we must prove cancellation in the prime sum.

Fix $j\ge1$ and put $T_j(x)=U_j(F_q(x)/2)$ for $x\in\F_q^\times$.
The sheaf in the proof of Lemma~\ref{lem:local-traces} has trace $(-1)^jT_j$,
is pure of weight zero, and has rank $j+1\ge2$. It is geometrically irreducible,
so it is isotypic and cannot be a sum of copies of a rank-one sheaf.
This rules out the exceptional case. By \cite[\S8.3.1(3)]{Katz}, its middle
extension is a Fourier sheaf, as required in \cite[Definition~1.3]{FKM}.
Its conductor is bounded in terms of $j$ alone by
\cite[proof of Theorem~5.2, p.~27 of the preprint]{FKM},
with $m=2$ and $\rho=\operatorname{Sym}^j$.

Let $A_j(Y)=\sum_{s\le Y,\ s\ {\rm prime}}T_j(s)$. For such a
nonexceptional isotypic trace function, the prime sum estimate of
Fouvry, Kowalski and Michel
\cite[Theorem~1.5, equation~(1.3)]{FKM} gives
\[
 |A_j(Y)|\ll_{j,\vartheta}Y(1+q/Y)^{1/12}q^{-\vartheta/2}
 \qquad(2\le Y<q,\quad 0<\vartheta<1/24).
\]
The sign $(-1)^j$ has absolute value one. For $Y=P,2P$ we have
$Y<q$, so only values at $s\in\F_q^\times$ occur. Taking the
difference between the two prime sums gives
\begin{align*}
 \left|\frac1M\sum_{p\in\mathcal P}U_j(F_q(p)/2)\right|
 &=\frac{|A_j(2P)-A_j(P)|}{M}
  \le\frac{|A_j(2P)|+|A_j(P)|}{M}\\
 &\ll_{j,\vartheta}\frac P M(1+q/P)^{1/12}q^{-\vartheta/2}
  \ll_{j,\vartheta}(\log Q)Q^{(1-b_0)/12-\vartheta/2}.
\end{align*}
Here $P/M\asymp\log P\ll\log Q$, $q/P\le 2Q^{1-b_0}$ and $q>Q$.
To obtain a negative exponent we need
$(1-b_0)/6<\vartheta<1/24$, which is possible precisely when $b_0>3/4$.
Fix such a $\vartheta$ and let $\kappa=\vartheta/2-(1-b_0)/12>0$.
The last bound is $O_{j,\vartheta}(Q^{-\kappa}\log Q)$ uniformly in
$P$ and $q$.

Write $B_{P,q}(f)=M^{-1}\sum_{p\in\mathcal P}f(F_q(p))$. For a
fixed polynomial $V(t)=\sum_{j=0}^D v_jU_j(t/2)$, the term $j=0$
contributes $v_0=\int V\,d\nu$. Summing the finitely many bounds for
$j\ge1$ gives
\[
 B_{P,q}(V)=\int V\,d\nu+O_{V,\vartheta}(Q^{-\kappa}\log Q).
\]
For a fixed interval $I\subseteq[-2,2]$ and any $\epsilon>0$, take
the two polynomials $V_-,V_+$ from the proof of
Lemma~\ref{lem:shrinkingmass}. They satisfy $V_-\le\mathbf1_I\le V_+$
and $\int(V_+-V_-)\,d\nu\le5\epsilon$. The inequalities
$B_{P,q}(V_-)\le B_{P,q}(\mathbf1_I)\le B_{P,q}(V_+)$ and
$\int V_-\,d\nu\le\nu(I)\le\int V_+\,d\nu$ imply
\[
 \big|B_{P,q}(\mathbf1_I)-\nu(I)\big|
 \le 5\epsilon+
 \max_{V\in\{V_-,V_+\}}\left|B_{P,q}(V)-\int V\,d\nu\right|.
\]
For fixed $\epsilon$, both polynomials are fixed as $Q\to\infty$.
The maximum tends to zero uniformly for
$Q^{b_0}\le P\le Q^{b_1}$ and $q\in\mathcal Q$.
Letting $\epsilon\downarrow0$ after taking the upper limit gives
$B_{P,q}(\mathbf1_I)=\nu(I)+o(1)$ uniformly in $P,q$.
For $I=[-a,a]$ this gives $\#E_2(q)/M=\nu([-a,a])+o(1)$ for every
$q\in\mathcal Q$. Lemma~\ref{lem:row-fixed} gives the same estimate
for $\#E_1(q)/M$ outside a set of $o(N)$ primes $q$.

It remains to bound $\nu([-a,a])$. For $0\le t\le a$,
$\sqrt{1-t^2/4}\le1-t^2/8$, so
\[
 \nu([-a,a])=\frac2\pi\int_0^a\sqrt{1-t^2/4}\,dt
 \le\frac2\pi\left(a-\frac{a^3}{24}\right)
 =\frac{584}{375\pi}<\frac12 .
\]
For every $q$ outside that exceptional set we have
\[
 \frac{\#(\mathcal P\setminus(E_1(q)\cup E_2(q)))}{M}
 \ge 1-\frac{\#E_1(q)}M-\frac{\#E_2(q)}M
 \ge 1-\frac{1168}{375\pi}-o(1).
\]
The strict inequality $584/(375\pi)<1/2$ gives a fixed positive margin.
Take $\theta=(1-1168/(375\pi))/2>0$.
For large $Q$, at least $\theta M$ primes $p$ satisfy
$|K(pq)|=|F_p(q)F_q(p)|>(4/5)^2=16/25$.
\end{proof}

\section{Three primes in a short interval}\label{sec:assembly}

\begin{proof}[Proof of Theorem~\ref{thm:osc}]
We will select three consecutive intervals in $(P,2P]$. The first and
third must contain a prime $p$ with $0<|K(pq)|<\eta$, and the second
must contain a prime $p$ with $|K(pq)|>c$. Fix one of the stated
values of $c$, let $\theta$ be as in Proposition~\ref{prop:high}, and set
\[
 h=\eta/2,\qquad A=\lceil16/\theta\rceil+1,\qquad
 B=\lceil AJ\rceil,\qquad m=M/B .
\]
To apply Proposition~\ref{prop:low}, we check \eqref{eq:low-regime}.
For large $Q$, we have $0<h<1/4$. By \eqref{eq:scales},
\[
 h^2\sqrt P=\frac14\left(\frac{\eta}{P^{-1/4}}\right)^2\to\infty,
 \qquad s:=\frac{PJL}{Qh}=2\frac{PJL/Q}{\eta}\to0.
\]
Also $M\sim P/\log P\asymp_{b_0,b_1}P/L$ and $B\asymp_A J$. Hence
\[
 hm\asymp_{b_0,b_1,A}\frac{hP}{JL}
 =\frac{1}{s}\,\frac{P^2}{Q}\to\infty,
\]
since $P^2/Q\ge Q^{2b_0-1}\to\infty$. In particular, $m\to\infty$.

List $\mathcal P=\{r_1<\cdots<r_M\}$ and put $k_i=\lfloor im\rfloor$
for $0\le i\le B$, so $k_0=0$ and $k_B=M$. Take $x_0=P$, $x_B=2P$
and $x_i=r_{k_i}$ for $1\le i<B$. For $I_i=(x_{i-1},x_i]$ we have
\[
 \mathcal P_i:=\mathcal P\cap I_i=\{r_{k_{i-1}+1},\ldots,r_{k_i}\},
 \qquad m_i:=\#\mathcal P_i=k_i-k_{i-1}.
\]
Each $m_i$ equals $\lfloor m\rfloor$ or $\lceil m\rceil$, so
$m/2\le m_i\le2m$ for all $i$ when $Q$ is large.

For $q\in\mathcal Q$, put
\[
 S_i(q)=\{p\in\mathcal P_i:|F_p(q)|<h\},\qquad
 T_i(q)=\{p\in\mathcal P_i:|K(pq)|>c\},
\]
and set $\mathcal D(q)=\{1\le i\le B:\#S_i(q)<c_0hm_i\}$ as in
the proof of Proposition~\ref{prop:low}. That proposition gives
$\#\{q\in\mathcal Q:\#\mathcal D(q)>B\sqrt{s}\}\ll_{b_0,b_1,A}N\sqrt{s}=o(N)$.
By Proposition~\ref{prop:high},
$\sum_i\#T_i(q)\ge\theta M$ except for $o(N)$ primes $q$.
The union of the two exceptional sets has size $o(N)$. For every $q$
outside this union we may therefore use both inequalities
\[
 \#\mathcal D(q)\le B\sqrt s,\qquad \sum_{i=1}^B\#T_i(q)\ge\theta M.
\]
Fix such a $q$ and write $D=\mathcal D(q)$, $S_i=S_i(q)$ and $T_i=T_i(q)$.
For $p\in S_i$, Proposition~\ref{prop:low} gives $0<|K(pq)|<2h=\eta$.

To obtain many choices for $p_1$, take
$C=\{1\le i\le B:\#T_i\ge\theta m/4\}$. Outside $C$ there are at most
$B\theta m/4=\theta M/4$ primes in the sets $T_i$ altogether. Thus
\[
 2m\,\#C\ \ge\sum_{i\in C}\#T_i
 =\sum_{i=1}^B\#T_i-\sum_{i\notin C}\#T_i
 \ge\theta M-\theta M/4=3\theta M/4,
\]
where the first inequality uses $\#T_i\le m_i\le2m$.
Consequently $\#C\ge3\theta B/8\ge\theta B/4$.

Next take $i\in C$ with two neighboring intervals and with
$i-1,i+1\notin D$. These conditions leave
\[
 C_1=C\setminus\bigl(\{1,B\}\cup(D-1)\cup(D+1)\bigr),
 \qquad D\pm1=\{j\pm1:j\in D\}.
\]
Indeed, each $j\in D$ can exclude at most $i=j-1$ and $i=j+1$.
Therefore
\[
 \#C_1\ge\theta B/4-2-2\#D.
\]
For every $i\in C_1$, the counts in the three intervals satisfy
\[
 \#S_{i-1}\ge c_0hm/2,\qquad \#T_i\ge\theta m/4,\qquad
 \#S_{i+1}\ge c_0hm/2.
\]

We now bound the length of the closed interval containing these primes.
For $i\in C_1$, put
\[
 H_i=[\min\mathcal P_{i-1},\max\mathcal P_{i+1}]
     =[r_{k_{i-2}+1},r_{k_{i+1}}].
\]
The bound on $m_i$ counts primes in $I_i$ but gives no bound for an
individual difference $r_{\ell+1}-r_\ell$. Instead sum these differences
over all $H_i$. Write $g_\ell=r_{\ell+1}-r_\ell$. Then
\[
 |H_i|=\sum_{k_{i-2}<\ell<k_{i+1}}g_\ell .
\]
If $r_\ell,r_{\ell+1}\in I_j$, the summand $g_\ell$ occurs only when
$j\in\{i-1,i,i+1\}$. If $r_\ell\in I_j$ and $r_{\ell+1}\in I_{j+1}$,
both intervals must belong to $I_{i-1},I_i,I_{i+1}$, so $i=j$ or $j+1$.
These cases exhaust the differences since every $I_j$ contains a prime.
Exchanging the order of summation gives
\[
 \sum_{i\in C_1}|H_i|
 =\sum_{\ell=1}^{M-1}g_\ell\,
     \#\{i\in C_1:k_{i-2}<\ell<k_{i+1}\}
 \le 3(r_M-r_1)\le3P.
\]
For $C_2=\{i\in C_1:|H_i|\le4P/J\}$, it follows that
$(4P/J)\#(C_1\setminus C_2)\le3P$. In particular,
\[
 \#C_2\ge\frac{\theta B}{4}-2-2B\sqrt{s}-\frac{3J}{4}
         \ge\frac{13}{4}J-o(J).
\]
Here $B\ge AJ$ and $\theta A/4\ge4$, while
$(2+2B\sqrt{s})/J\to0$ since $B\asymp_A J$ and $s\to0$.
This lower bound is uniform in the chosen $q$.

Choose one residue class modulo $3$ containing at least
$\#C_2/3\gg J$ elements of $C_2$, and denote these indices by $C_3$.
For $i<j$ in $C_3$, we have $j\ge i+3$ and hence
$\max\mathcal P_{i+1}<\min\mathcal P_{j-1}$. Thus $H_i\cap H_j$ is
empty. For each $i\in C_3$, select
$p_0\in S_{i-1}$, $p_1\in T_i$ and $p_2\in S_{i+1}$.
The three sets are nonempty by the count above and $hm\to\infty$.
Their order gives $p_0<p_1<p_2$, and their definitions give
\eqref{eq:pattern}. Moreover $p_2-p_0\le |H_i|\le4P/J$.
The constants in the interval count depend only on $b_0,b_1,c$.

Finally let $P=Q^\beta$, $\eta=Q^{-\delta}$ and
$J=\lfloor Q^\gamma\rfloor$. With $b_0=b_1=\beta$,
\[
 \frac{P^{-1/4}}{\eta}=Q^{\delta-\beta/4},\qquad
 \frac{PJL}{Q\eta}\le Q^{\beta+\gamma+\delta-1}\log Q .
\]
By \eqref{eq:powers} both exponents are negative, so the two ratios
tend to zero. Since $J\sim Q^\gamma$, the number of disjoint intervals
is $\gg Q^\gamma$ and their lengths are $O(Q^{\beta-\gamma})$.
\end{proof}

\begin{corollary}[Counts of triples and pairs]\label{cor:count}
Under the hypotheses of Theorem~\ref{thm:osc}, for every $q$ outside
the exceptional set in its proof there are $\gg\eta^2 M^3/J^2$ ordered
triples $p_0<p_1<p_2$ in $\mathcal P$ satisfying \eqref{eq:pattern}
and $p_2-p_0\le4P/J$. Different triples may share primes.
For each $\sigma\in\{-1,1\}$ there are also $\gg\eta M^2/J$
ordered pairs $p<p'$ with $\sigma(K(p'q)-K(pq))>c/2$. Both primes
of each pair lie in one of the intervals $H_i$ selected above.
\end{corollary}

\begin{proof}
Fix such a $q$ and use the sets $C_3,S_i,T_i$ from the proof of
Theorem~\ref{thm:osc}. For each $i\in C_3$, every element of
$S_{i-1}\times T_i\times S_{i+1}$ is a triple satisfying
\eqref{eq:pattern} and $p_2-p_0\le4P/J$. These sets of triples are
disjoint for different $i$ because the corresponding $H_i$ are
disjoint. The number of triples is therefore at least
\[
 \sum_{i\in C_3}\#S_{i-1}\,\#T_i\,\#S_{i+1}
 \ge \#C_3\,(c_0hm/2)^2(\theta m/4)
 \gg Jh^2m^3\asymp_A\frac{\eta^2M^3}{J^2},
\]
using $h=\eta/2$, $m=M/B$ and $B\asymp_A J$.

For the pairs, take $Q$ large enough that $\eta<c/2$ and fix
$\sigma\in\{-1,1\}$. For $i\in C_3$ and $r\in T_i$ there are two cases.
If $\sigma K(rq)>c$, each $p\in S_{i-1}$ gives $p<r$ and
\[
 \sigma(K(rq)-K(pq))\ge\sigma K(rq)-|K(pq)|>c-\eta>c/2 .
\]
If $\sigma K(rq)<-c$, each $p'\in S_{i+1}$ gives $r<p'$ and
\[
 \sigma(K(p'q)-K(rq))\ge-|K(p'q)|-\sigma K(rq)>c-\eta>c/2 .
\]
Since $|K(rq)|>c$, one of the two cases holds for every $r\in T_i$.
Thus $r$ contributes at least $\min(\#S_{i-1},\#S_{i+1})$ distinct
pairs for this $\sigma$. In each pair, $r$ is the unique prime $v$
with $|K(vq)|>c$, since at the other prime the absolute value is below $\eta$. Different $i$
also give distinct pairs. The count for each $\sigma$ is therefore at least
\[
 \sum_{i\in C_3}\#T_i\min(\#S_{i-1},\#S_{i+1})
 \ge \#C_3\,(\theta m/4)(c_0hm/2)
 \gg Jhm^2\asymp_A\frac{\eta M^2}{J}.
\]
\end{proof}

\section{Choice of parameters and small values at semiprime moduli}
\label{sec:parameters}
\subsection{Number and length of the intervals}

Put $P=Q^\beta$, $\eta=Q^{-\delta}$ and $J=\lfloor Q^\gamma\rfloor$.
Theorem~\ref{thm:osc} gives $\gg Q^\gamma$ disjoint intervals of length
$O(Q^{\beta-\gamma})$. Fix $\delta>0$, so that the required bound for
$|K(p_0q)|$ and $|K(p_2q)|$ is $Q^{-\delta}$. We determine the supremum of
the count exponent $\gamma$ and the infimum of the length exponent
$\lambda=\beta-\gamma$ under \eqref{eq:powers}.

For $c=((\beta-1/2)/400)^2$ put $\beta_*=1/2$, and for $c=16/25$ put
$\beta_*=3/4$. In both cases $\beta>\beta_*$. Together with
$4\delta<\beta$ and $\beta+\delta+\gamma<1$, this gives
\[
 d<\beta<1-\delta,\qquad 0<\gamma<1-\beta-\delta,
 \qquad d=\max(\beta_*,4\delta).
\]
Such a $\beta$ exists exactly when $d<1-\delta$. In particular
$4\delta<1-\delta$, which gives $\delta<1/5$. Conversely, if
$0<\delta<1/5$, then $4\delta<1-\delta$ and
$\beta_*\le3/4<4/5<1-\delta$. We can take any
$\beta\in(d,1-\delta)$ and, for example, $\gamma=(1-\beta-\delta)/2$.

For each admissible pair,
\[
 \gamma<1-\beta-\delta<1-d-\delta,\qquad
 \lambda=\beta-\gamma>\beta-(1-\beta-\delta)>2d+\delta-1.
\]
To see that both bounds are sharp within \eqref{eq:powers}, take
$0<u<(1-d-\delta)/2$ and put
\[
 \beta=d+u,\qquad \gamma=1-\beta-\delta-u=1-d-\delta-2u.
\]
Then $\gamma>0$, $\beta+\delta+\gamma=1-u<1$ and
$\lambda=2d+\delta-1+3u$. Each fixed $u$ gives admissible exponents.
Taking $u\downarrow0$ gives
\begin{equation}\label{eq:frontier}
 \sup\gamma=1-d-\delta,\qquad \inf\lambda=2d+\delta-1.
\end{equation}
The inequalities above are strict, so neither bound is attained.
For $\delta\le\beta_*/4$, substitute $d=\beta_*$ in \eqref{eq:frontier}.
This gives $(1/2-\delta,\delta)$ for $\beta_*=1/2$, and
$(1/4-\delta,1/2+\delta)$ for $\beta_*=3/4$. In the first case $c$
depends on the chosen $\beta$. For $\beta_*/4<\delta<1/5$ we have
$d=4\delta$, giving $(1-5\delta,9\delta-1)$.

The following choices satisfy \eqref{eq:powers}.
\begin{center}
\begin{tabular}{@{}ccccc@{}}
\toprule
$\beta$ & $\delta$ & $\gamma$ & $\lambda=\beta-\gamma$ & $c$\\
\midrule
$0.900$ & $0.090$ & $0.001$  & $0.899$  & $16/25$\\
$0.760$ & $0.090$ & $0.145$  & $0.615$  & $16/25$\\
$0.510$ & $0.090$ & $0.395$  & $0.115$  & $((\beta-1/2)/400)^2$\\
$0.797$ & $0.199$ & $0.0035$ & $0.7935$ & $16/25$\\
\bottomrule
\end{tabular}
\end{center}
For instance, when $\delta=0.090$ and $c=16/25$, we have $d=0.75$.
The bounds in \eqref{eq:frontier} are then $0.16$ and $0.59$.
The choice $\beta=0.760$, $\gamma=0.145$ gives $\gg Q^{0.145}$
intervals of length $O(Q^{0.615})$ for almost all $q\in\mathcal Q$.
For the choice with $\delta=0.199$, the two strict inequalities are
$4\delta=0.796<0.797$ and $\beta+\delta+\gamma=0.9995<1$.

Next express $Q^{-\delta}$ in terms of $n=pq$. Since $PQ<n\le4PQ$
and $P=Q^\beta$, we have $n\asymp Q^{1+\beta}$, hence
$Q^{-\delta}\asymp n^{-\delta/(1+\beta)}$. At fixed $\beta$, an
admissible $\gamma>0$ exists precisely when
$0<\delta<\min(\beta/4,1-\beta)$. Indeed, the first bound is
$4\delta<\beta$, and the second ensures that $(0,1-\beta-\delta)$
contains a choice of $\gamma$. The supremum of $\delta/(1+\beta)$ at
this $\beta$ is therefore
\[
 f(\beta)=
 \begin{cases}
 \beta/(4(1+\beta)),&1/2<\beta\le4/5,\\
 (1-\beta)/(1+\beta),&4/5\le\beta<1.
 \end{cases}
\]
The two formulas meet at $\beta/4=1-\beta$, that is, at $\beta=4/5$.
Their derivatives are $1/(4(1+\beta)^2)>0$ and $-2/(1+\beta)^2<0$,
respectively. Thus $\max f=f(4/5)=(1/5)/(9/5)=1/9$. At this $\beta$,
\eqref{eq:powers} requires $\delta<1/5$.

For fixed $b,t>0$, take
\begin{equation}\label{eq:critical}
 J=\lfloor L^b\rfloor,\qquad P=(Q/L^{b+1})^{4/5},\qquad
 \eta=P^{-1/4}L^t .
\end{equation}
Both ratios in \eqref{eq:scales} are at most $L^{-t}$, and
$Q^{31/40}\le P\le Q^{4/5}$ for large $Q$. Thus, for almost all
$q\in\mathcal Q$, Theorem~\ref{thm:osc} gives $\gg L^b$ disjoint intervals
of length $O(P/L^b)$ satisfying \eqref{eq:pattern} with $c=16/25$.
For $n=p_iq$ with $i=0,2$, the identity $PQ=P^{9/4}L^{b+1}$ gives
$\eta\asymp n^{-1/9}(\log n)^{(b+1)/9+t}$.
\par

\subsection{The critical exponent \texorpdfstring{$1/9$}{1/9}}

\begin{proof}[Proof of Corollary~\ref{cor:small}]
With $L=\log Q$, choose $P$ so that $P^{-1/4}=PL/Q$, and set
\[
 P=(Q/L)^{4/5},\qquad h=R P^{-1/4},
\]
where $R\ge1$ is a constant to be fixed below. For large $Q$ we have
$Q^{31/40}\le P\le Q^{4/5}$, since
$P/Q^{31/40}=Q^{1/40}L^{-4/5}\to\infty$. We use
$b_0=31/40$ and $b_1=4/5$ in \eqref{eq:row-dual-sieve}.

For each fixed $R$, we have $0<h<1/4$ for large $Q$ and
$h^2\sqrt P=R^2$. The two bounds for $\mu_p(h)$ in the proof
of Lemma~\ref{lem:shrinkingmass}, before passage to the limit, give
absolute constants $c,C,C'>0$ such that for every $p\in\mathcal P$,
\[
 (1-1/p)ch-\frac{C'}{h\sqrt p}\le\mu_p(h)
 \le(1-1/p)Ch+\frac{C'}{h\sqrt p}.
\]
Here $1/(h^2\sqrt p)\le R^{-2}$. Choose $R_0\ge1$ so that
$C'/R_0^2\le c/4$. Since $1-1/p\ge1/2$, for every fixed $R\ge R_0$
and sufficiently large $Q$ we have
\[
 c_1h\le\mu_p(h)\le c_2h\qquad(p\in\mathcal P),\qquad
 c_1=c/4,\quad c_2=C+C'.
\]
In particular, $c_1,c_2$ are independent of $R$.

For $q\in\mathcal Q$, set
\[
 X(q)=\#\{p\in\mathcal P:|F_p(q)|<h\},\qquad
 \bar\mu=\frac1M\sum_{p\in\mathcal P}\mu_p(h),\qquad
 D(q)=\frac{X(q)}{M}-\bar\mu .
\]
Then $MD(q)=\sum_{p\in\mathcal P}T_{p,h}(q)$. Fourier inversion and
$\widehat T_{p,h}(0)=0$ allow us to apply \eqref{eq:row-dual-sieve}
with $\mathcal S=\mathcal P$ and $v_{p,t}=\widehat T_{p,h}(t)$. Using
\eqref{eq:boolean-variance} and $\mu_p(h)\le c_2h$, we obtain
\begin{align*}
 \mathbb E_q|D(q)|^2
 &\le \frac{C_0P^2}{LNM^2}\sum_{p\in\mathcal P}
                   \sum_{t=1}^{p-1}|\widehat T_{p,h}(t)|^2\\
 &=\frac{C_0P^2}{LNM^2}\sum_{p\in\mathcal P}\mu_p(h)(1-\mu_p(h))
 \le\frac{C_0c_2P^2h}{LNM},
\end{align*}
where $C_0$ depends only on $b_0,b_1$.
If $X(q)=0$, then $|D(q)|=\bar\mu\ge c_1h$. Since
$M\asymp P/L$ and $N\asymp Q/L$, it follows that
\[
 \frac{\#\{q\in\mathcal Q:X(q)=0\}}{N}
 \le\frac{\mathbb E_q|D(q)|^2}{c_1^2h^2}
 \ll\frac{P^2}{LNMh}\ll\frac{PL}{Qh}=\frac1R .
\]
All implied constants here are independent of $R$. Fix $R\ge R_0$
large enough that the last bound is at most $1/2$.
For every sufficiently large $Q$, at least $N/2$ primes $q\in\mathcal Q$
then admit a prime $p\in\mathcal P$ with $|F_p(q)|<h$.

Choose such $p,q$ and put $n=pq$. Since $2P<Q$ for large $Q$, the
primes are distinct. The nonvanishing in Section~2.1, \eqref{eq:crt}
and $|F_q(p)|\le2$ give
\[
 0<|K(n)|=|F_p(q)F_q(p)|<2R P^{-1/4}.
\]
By the choice of $P$, $Q=P^{5/4}L$. Hence $PQ<n\le4PQ$ gives
$n\asymp P^{9/4}L$ and $P^{-1/4}\asymp n^{-1/9}L^{1/9}$.
Also $\log n=(9/5)L-(4/5)\log L+O(1)\asymp L$, so
\[
 0<|K(n)|\ll n^{-1/9}(\log n)^{1/9}.
\]
Taking $Q=2^k$ gives such an $n>PQ\to\infty$ for every sufficiently
large $k$. Thus infinitely many distinct $n$ satisfy \eqref{eq:small-cor}
after multiplication by $\sqrt n$, since $1/2-1/9=7/18$.
\end{proof}

\section*{Acknowledgments}
This work was supported by National Natural Science Foundation of China (No. 12671012).

\section*{AI use}
OpenAI's ChatGPT is used to assist in understanding literature and participate in the proof 
discussion of paper. It is also used to check the first draft of the paper and polish the language.
We take full responsibility for the mathematical arguments, results, and final text.

\end{document}